\documentclass[11pt, a4paper]{amsart}
\usepackage{amsmath,amssymb,amsfonts}

\usepackage{mathpazo}
\usepackage{a4wide}
\usepackage{graphicx}

\usepackage{bm}% bold math
\usepackage[breaklinks=true]{hyperref}

\usepackage{xcolor}

\usepackage[capitalize]{cleveref}

\newtheorem{thm}{Theorem}[section]
\newtheorem*{thm*}{Theorem}

\newtheorem{lem}[thm]{Lemma}

\theoremstyle{definition}
\newtheorem{definition}[thm]{Definition}
\newtheorem{expl}[thm]{Example}

\newtheorem{rem}[thm]{Remark}

    \DeclareFontFamily{U}{wncy}{}
    \DeclareFontShape{U}{wncy}{m}{n}{<->wncyr10}{}
    \DeclareSymbolFont{mcy}{U}{wncy}{m}{n}
    \DeclareMathSymbol{\Sha}{\mathord}{mcy}{"58}

\numberwithin{equation}{section}

\renewcommand{\i}{\mathrm{i}}

\renewcommand{\i}{\mathrm{i}}

\begin{document}

\title{The complex-valued Kuramoto model \\ on Cartesian products and joins of graphs}
\author{Tung T. Nguyen}
\address{Department of Mathematics, Elmhurst University, Illinois, USA}
 \email{tung.nguyen@elmhurst.edu}
\keywords{Kuramoto model, Complex-valued Kuramoto models, Cartesian products of graphs, Joins of graphs}
\subjclass[2020]{Primary 34C15; Secondary 05C76, 34C20}
\maketitle
\begin{abstract}
Recent work on the complex-valued Kuramoto model has provided new
insights into various phenomena in networks of phase oscillators,
including chimeras, traveling waves, and transitions to synchronization.
In this article, we show that two constructions for the original Kuramoto
model extend to the complex-valued Kuramoto model. More specifically, we show that solutions on Cartesian
products can be composed from solutions on the two factors, and
solutions on joins of regular weighted graphs can be obtained by
broadcasting solutions of a reduced system. Furthermore,  both constructions are
preserved by the phase reset in the windowed approach. 
\end{abstract}

\section{Introduction}
Networks of phase oscillators provide a mathematical framework for
studying how connections between individual oscillators shape
collective activity in biological and physical systems. The Kuramoto
model is central to this line of research and is widely used to study
various phenomena in nature such as synchronization, chimeras, traveling waves  \cite{kuramoto1975self,strogatz2000kuramoto}.  Given a network on \(N\) vertices with weighted adjacency matrix
\(A=(a_{ij})\), the Kuramoto model is given by the following system of ODEs 
\[
    \dot{\theta}_i
    = \sum_{j=1}^{N} a_{ij}\sin(\theta_j-\theta_i),
    \qquad i=1,\ldots,N.
\]
The resulting dynamics depend on both the network structure and the
nonlinear sine coupling. In general, closed-form solutions of the
original Kuramoto model are often unavailable. The complex-valued Kuramoto
model introduced in \cite{budzinski2021simple, muller2021algebraic}
provides a related system that can be solved explicitly. As we explain
in Section~\ref{sec:ckm}, an exponential change of variables turns the
complex-valued equations into a linear system, whose solution is given
by a matrix exponential.

In previous work, we discussed the Kuramoto model on multi-layer and multi-level networks. More specifically, we showed how to compose solutions of the original
Kuramoto model on Cartesian products \cite{jain2023composed} and how
to broadcast solutions from a reduced network to a join
\cite{nguyen2022broadcasting}. In this article, we show that the
same mechanisms apply to the complex-valued Kuramoto model as well. We also show that both constructions are preserved by the phase reset used in the windowed approach. This work  provides further evidence that the properties of the complex-valued Kuramoto model could shed new light on the original nonlinear, real-valued Kuramoto model. 
\section{The original and complex-valued Kuramoto models} \label{sec:ckm}

Let \(G\) be a weighted graph on \(N\) vertices with adjacency matrix
\(A=(a_{ij})\). We consider the Kuramoto model on $G$ described by the following system of ODEs 
\begin{equation}\label{eq:original-km}
    \dot{\theta}_i
    = \sum_{j=1}^{N} a_{ij}\sin(\theta_j-\theta_i),
    \qquad i=1,\ldots,N.
\end{equation}
This is a non-linear system of ODEs and in general admits no closed-form solutions. Therefore, we often have to rely on numerical approximations in order to understand the system's behavior.

Recently, the complex-valued Kuramoto model~\cite{muller2021algebraic} has been introduced in an attempt to overcome this nonlinear challenge. The complex-valued Kuramoto model is given by
\begin{equation}\label{eq:complex-km}
    \dot{\zeta}_i
    = \sum_{j=1}^{N} a_{ij}
      \bigl[\sin(\zeta_j-\zeta_i)-\i\cos(\zeta_j-\zeta_i)\bigr],
    \qquad \zeta_i\in\mathbb{C}.
\end{equation}
Here $\zeta_i$ is a complex number.  Let \(z_i=e^{\i\zeta_i}\). By Euler's formula, we obtain (see \cite{budzinski2021simple}) 
\[
    \dot{z}_i
    = \i e^{\i\zeta_i}\dot{\zeta}_i
    = \sum_{j=1}^{N} a_{ij}e^{\i\zeta_j}.
\]
Thus \(\dot{\bm{z}}=A\bm{z}\), and the solution is
\begin{equation}\label{eq:complex-km-solution}
    \bm{z}(t)=e^{tA}\bm{z}(0).
\end{equation}

Let \(\bm{\theta}(0)\) be the initial phase vector of the original
Kuramoto model, and set \(\bm{z}(0)=e^{\i\bm{\theta}(0)}\). We write
\[
    \psi_i(t):=\operatorname{Re}\zeta_i(t).
\]
Since \(z_i(t)=e^{\i\zeta_i(t)}\), we have
\[
    \psi_i(t)\equiv \arg z_i(t)
    = \arg\bigl((e^{tA}e^{\i\bm{\theta}(0)})_i\bigr)
    \pmod{2\pi}.
\]

As explained in \cite{budzinski2021simple}, the real phase vector
\(\bm{\psi}(t)\) obtained from the complex-valued model can be used to
approximate the solution \(\bm{\theta}(t)\) of the original Kuramoto
model through a windowed approach. A systematic analysis of the
approximation error is given in \cite{delabays2026error}.

\section{Composed solutions on Cartesian products of graphs}

We first recall the definition of the Cartesian product of two graphs. 
\begin{definition}
Let \(G\) and \(H\) be weighted graphs on $n$ and $m$ vertices with adjacency matrices
\(A=(a_{ij})\) and \(B=(b_{\ell k})\), respectively. The
\emph{Cartesian product} \(G\square H\) has vertex set
\(V(G)\times V(H)\). Two distinct vertices \((i,\ell)\) and
\((j,k)\) are adjacent if either
\begin{enumerate}
    \item \(\ell=k\) and \(i\) is adjacent to \(j\) in \(G\), in which
    case the edge has weight \(a_{ij}\); or
    \item \(i=j\) and \(\ell\) is adjacent to \(k\) in \(H\), in which
    case the edge has weight \(b_{\ell k}\).
\end{enumerate}
\end{definition}

We can therefore view \(G\square H\) as \(m\) copies of \(G\), one for each vertex
of \(H\). The vertex \((i,\ell)\) is vertex \(i\) in layer \(\ell\).
Ordering the vertices by layer, we obtain the following block form
for the adjacency matrix \(K\) of the product.
\begin{equation}\label{eq:product-block-matrix}
    K =
    \begin{pmatrix}
        A           & b_{12}I_n & \cdots & b_{1m}I_n \\
        b_{21}I_n   & A         & \cdots & b_{2m}I_n \\
        \vdots      & \vdots    & \ddots & \vdots \\
        b_{m1}I_n   & b_{m2}I_n & \cdots & A
    \end{pmatrix},
\end{equation}
where \(I_n\) is the \(n\times n\) identity matrix and \(b_{\ell\ell}=0\).
For matrices \(D=(d_{\ell k})\) and \(C\), the Kronecker product
\(D\otimes C\) is the block matrix with block \(d_{\ell k}C\) in
position \((\ell,k)\). Thus \eqref{eq:product-block-matrix} can be
written as the Kronecker sum
\begin{equation}\label{eq:product-kronecker-sum}
    K=B\otimes I_n+I_m\otimes A.
\end{equation}

For column vectors \(\bm{x}=(x_i)_{i=1}^n\) and
\(\bm{y}=(y_\ell)_{\ell=1}^m\), the tensor product
\(\bm{y}\otimes\bm{x}\) is the column vector obtained by stacking
the blocks \(y_1\bm{x},\ldots,y_m\bm{x}\). In our layer ordering,
its entry at vertex \((i,\ell)\) is \(y_\ell x_i\).

\begin{expl}
Figure~\ref{fig:cartesian-product} illustrates the block construction
for \(G=C_4\) and \(H=K_2\). Each layer is a copy of \(C_4\).
The off-diagonal block is \(I_4\), since vertex \(i\) in the first
layer is connected only to vertex \(i\) in the second layer.

\begin{figure}[htbp]
    \centering
    \includegraphics[width=0.7\linewidth]{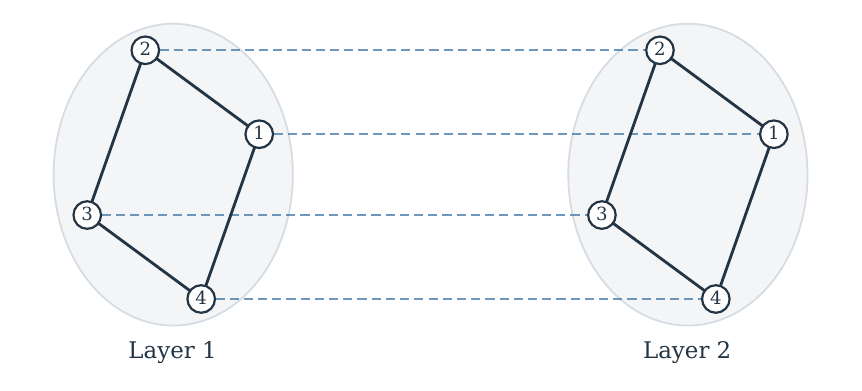}
    \caption{The Cartesian product \(C_4\square K_2\).
    Dashed edges indicate connections between layers.}
    \label{fig:cartesian-product}
\end{figure}
\end{expl}

In previous work \cite[Sec.IV]{jain2023composed}, we showed that
solutions of the original Kuramoto model on \(G\) and \(H\) can be
added to obtain a solution on \(G\square H\). More precisely,
\[
    \theta_{\ell,i}(t)=\theta_i^G(t)+\theta_\ell^H(t),
\]
where \(\bm{\theta}^G(t)\) and \(\bm{\theta}^H(t)\) are the solutions
on \(G\) and \(H\), respectively. Our result below shows that the solutions of the complex-valued Kuramoto models on \(G\) and
\(H\) compose by multiplication. With the initial phases chosen
additively, the real part of the complex phase at \((i,\ell)\) is
the sum of the corresponding real parts on \(G\) and \(H\):
\[
    \psi_{\ell,i}(t)=\psi_i^G(t)+\psi_\ell^H(t).
\]

\begin{thm}\label{prop:complex-km-product}
Let \(\bm{\theta}^G(0)\) and \(\bm{\theta}^H(0)\) be the initial
phase vectors on \(G\) and \(H\), respectively, and let
\[
    \bm{x}(t)=e^{tA}e^{\i\bm{\theta}^G(0)},
    \qquad
    \bm{y}(t)=e^{tB}e^{\i\bm{\theta}^H(0)}.
\]
Then the solution of the complex-valued Kuramoto model on \(G\square H\) with initial phase
\(\theta_i^G(0)+\theta_\ell^H(0)\) at \((i,\ell)\) is
\begin{equation}\label{eq:product-composed-solution}
    \bm{z}(t)=\bm{y}(t)\otimes\bm{x}(t).
\end{equation}
In particular, the solution in layer \(\ell\) is
\(y_\ell(t)\bm{x}(t)\). The corresponding real phases
satisfy
\[
    \psi_{\ell,i}(t)
    \equiv \psi_i^G(t)+\psi_\ell^H(t)\pmod{2\pi},
\]
where \(\psi_{\ell,i}(t)\), \(\psi_i^G(t)\), and \(\psi_\ell^H(t)\)
are the phases obtained by taking the arguments of \(z_{\ell,i}(t)\),
\(x_i(t)\), and \(y_\ell(t)\), respectively.
\end{thm}

\begin{proof}
The two terms in \eqref{eq:product-kronecker-sum} commute, since
their product in either order is \(B\otimes A\). Therefore,
\begin{align*}
    e^{tK}
    &= e^{t(B\otimes I_n)}e^{t(I_m\otimes A)} \\
    &= (e^{tB}\otimes I_n)(I_m\otimes e^{tA})
     = e^{tB}\otimes e^{tA}.
\end{align*}
The second equality follows by expanding each exponential in a
power series.

The initial entry at \((i,\ell)\) is
\(e^{\i(\theta_i^G(0)+\theta_\ell^H(0))}
=e^{\i\theta_\ell^H(0)}e^{\i\theta_i^G(0)}\).
Hence \(\bm{z}(0)=\bm{y}(0)\otimes\bm{x}(0)\), and
\begin{align*}
    \bm{z}(t)
    &= e^{tK}\bm{z}(0) \\
    &= (e^{tB}\otimes e^{tA})
       (\bm{y}(0)\otimes\bm{x}(0)) \\
    &= (e^{tB}\bm{y}(0))\otimes(e^{tA}\bm{x}(0))
     = \bm{y}(t)\otimes\bm{x}(t).
\end{align*}
Taking the argument of \(z_{\ell,i}(t)=y_\ell(t)x_i(t)\) gives
\[
    \psi_{\ell,i}(t)
    \equiv \psi_i^G(t)+\psi_\ell^H(t)\pmod{2\pi}.
\]

\end{proof}

\section{Broadcasting solutions on a join}

Let \(G\) be a weighted graph on \(\{1,\ldots,d\}\), with adjacency
matrix \(B=(b_{\ell k})\). For each \(\ell\), let \(G_\ell\) be a graph on
\(n_\ell\) vertices whose adjacency matrix \(A_\ell\) has constant row
sum \(r_\ell\) (in other words, $G_\ell$ is a regular weighted graph).  The join \(G[G_1,\ldots,G_d]\) couples each vertex of
\(G_\ell\) to every vertex of \(G_k\) with weight \(b_{\ell k}\) for
\(\ell\ne k\). If \(J_{p,q}\) denotes the \(p\times q\) all-ones matrix,
then the adjacency matrix of the join is
\[
 A=
    \begin{pmatrix}
        A_1 & b_{12}J_{n_1,n_2} & \cdots & b_{1d}J_{n_1,n_d}\\
        b_{21}J_{n_2,n_1} & A_2 & \cdots & b_{2d}J_{n_2,n_d}\\
        \vdots & \vdots & \ddots & \vdots\\
        b_{d1}J_{n_d,n_1} & b_{d2}J_{n_d,n_2} & \cdots & A_d
    \end{pmatrix}.
\]

\begin{expl}

Figure~\ref{fig:graph-join} illustrates the join \(K_2[G_1,G_2]\)
with \(G_1=G_2=C_4\). Every vertex of \(G_1\) is connected to every
vertex of \(G_2\).
\begin{figure}[htbp]
    \centering
    \includegraphics[width=0.7\linewidth]{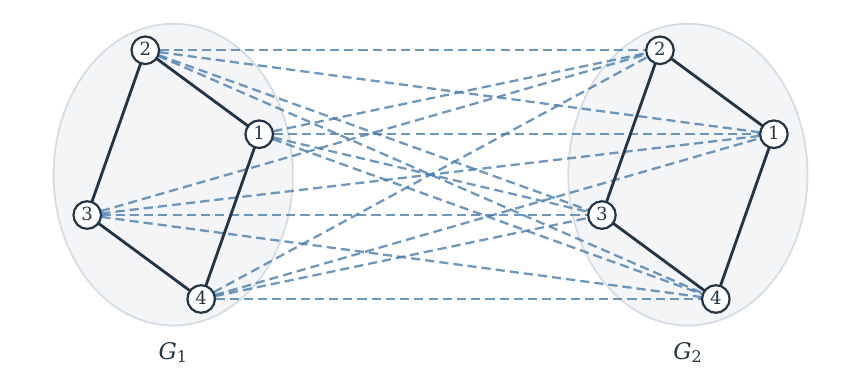}
    \caption{The join \(K_2[C_4,C_4]\).
    Dashed edges indicate connections between subnetworks.}
    \label{fig:graph-join}
\end{figure}
\end{expl}

Taking the common row sum of each block gives the reduced matrix
\[
    \bar A=
    \begin{pmatrix}
        r_1 & b_{12}n_2 & \cdots & b_{1d}n_d\\
        b_{21}n_1 & r_2 & \cdots & b_{2d}n_d\\
        \vdots & \vdots & \ddots & \vdots\\
        b_{d1}n_1 & b_{d2}n_2 & \cdots & r_d
    \end{pmatrix}.
\]

We remark that, in the original Kuramoto model, the diagonal entry \(r_\ell\)
contributes \(r_\ell\sin(\theta_\ell-\theta_\ell)=0\), as noted in
\cite[Section 2.2]{nguyen2022broadcasting}. In the 
complex-valued Kuramoto model, it contributes \(r_\ell w_\ell(t)\) to
\(\dot w_\ell(t)\), so we retain it in \(\bar A\).

In \cite[Section 2.2, Eqs.~(2.9)--(2.10)]{nguyen2022broadcasting},
we showed that a solution \(\bar{\bm{\theta}}(t)\) of the reduced
Kuramoto model can be broadcast to the full network by setting
\(\theta_{\ell,i}(t)=\bar{\theta}_\ell(t)\) for every vertex \(i\)
in subnetwork \(\ell\).  For joins of connected, undirected subnetworks with nonnegative
weights, we also showed that an equilibrium of the reduced model is linearly stable if and
only if the corresponding broadcast equilibrium is linearly stable
in the full network (see \cite[Prop.~3.4]{nguyen2022broadcasting}.)

We now show that this construction also works for the complex-valued Kuramoto 
model. For \(\bm{w}=(w_1,\ldots,w_d)^{\mathsf T}\) in the reduced
model, we denote by \(\bm{w}^{\otimes}\) its broadcast to the full
network, obtained by assigning \(w_\ell\) to every vertex of \(G_\ell\). We will start with the following lemma which is stated in  \cite[Eq.~(3.2)]{minac2025joins} with \(\lambda=0\). We provide here a short proof for completeness.

\begin{lem}\label{lem:broadcast-block-identity}
For every \(\bm{w}\in\mathbb{C}^d\), every integer \(q\geq 0\), and
every \(t\in\mathbb{R}\), we have
\[
    \begin{aligned}
        A\bm{w}^{\otimes} &= (\bar A\bm{w})^{\otimes},\\
        A^q\bm{w}^{\otimes} &= (\bar A^q\bm{w})^{\otimes},\\
        e^{tA}\bm{w}^{\otimes} &= (e^{t\bar A}\bm{w})^{\otimes}.
    \end{aligned}
\]
\end{lem}

\begin{proof}
Let \(\bm{1}_n\) be the all-ones column vector of length \(n\).
We use \(A_\ell\bm{1}_{n_\ell}=r_\ell\bm{1}_{n_\ell}\) and
\(J_{n_\ell,n_k}\bm{1}_{n_k}=n_k\bm{1}_{n_\ell}\).
The \(\ell\)-th block of \(A\bm{w}^{\otimes}\) is then
\[
    \left(r_\ell w_\ell+\sum_{k\ne\ell}b_{\ell k}n_k w_k\right)
    \bm{1}_{n_\ell}
    =(\bar A\bm{w})_\ell\bm{1}_{n_\ell}.
\]
This proves the first identity. Applying it repeatedly gives the
identity for \(A^q\), with \(q=0\) immediate. Since broadcasting is
a linear map between finite-dimensional spaces, the exponential series gives
\[
    e^{tA}\bm{w}^{\otimes}
    =\sum_{q=0}^{\infty}\frac{t^q}{q!}(\bar A^q\bm{w})^{\otimes}
    =\left(\sum_{q=0}^{\infty}\frac{t^q}{q!}\bar A^q\bm{w}\right)^{\otimes}
    =(e^{t\bar A}\bm{w})^{\otimes}.
\]
\end{proof}
\begin{thm}
Let \(\bm{w}(t)\) be a solution of the reduced complex-valued model
\(\dot{\bm{w}}=\bar A\bm{w}\). Then
\[
    \bm{z}(t)=\bm{w}(t)^{\otimes}
\]
is a solution of the full complex-valued model
\(\dot{\bm{z}}=A\bm{z}\). In particular, the real phase
\(\psi_{\ell,i}(t)\) at vertex \(i\) of \(G_\ell\) satisfies
\[
    \psi_{\ell,i}(t)\equiv\arg w_\ell(t)\pmod{2\pi},
    \qquad i=1,\ldots,n_\ell.
\]
\end{thm}

\begin{proof}
With initial condition \(\bm{z}(0)=\bm{w}(0)^{\otimes}\),
Lemma~\ref{lem:broadcast-block-identity} gives
\[
    \bm{z}(t)
    =e^{tA}\bm{w}(0)^{\otimes}
    =\bigl(e^{t\bar A}\bm{w}(0)\bigr)^{\otimes}
    =\bm{w}(t)^{\otimes}.
\]
The last statement follows by taking the argument in each coordinate.
\end{proof}
\begin{rem}
In the windowed approach \cite{budzinski2021simple, delabays2026error}, we solve the
complex-valued model over a time interval of length \(\tau\).
At the end of the interval, we reset each coordinate to have
modulus one while keeping its phase. Thus, if \(\bm{z}\) is the
initial state of one window, the initial state of the next is
\(P(e^{\tau A}\bm{z})\), where \(P(\bm{z})_i=z_i/|z_i|\).

The reset preserves both constructions considered in this note:
\[
    P(\bm{y}\otimes\bm{x})=P(\bm{y})\otimes P(\bm{x}),
    \qquad
    P(\bm{w}^{\otimes})=P(\bm{w})^{\otimes}.
\]
The first identity follows from \(|y_\ell x_i|=|y_\ell||x_i|\),
and the second follows because normalization acts coordinatewise.
Theorem~3.3 and Lemma~4.2 show that the evolution within each window
also preserves these forms. Therefore, starting from composed or
broadcast initial data, we can solve on the smaller networks at
every window and reconstruct the solution on the full network.
\end{rem}

\section{Numerical Examples}
\begin{figure}[htbp]
    \centering
    \includegraphics[width=\linewidth]{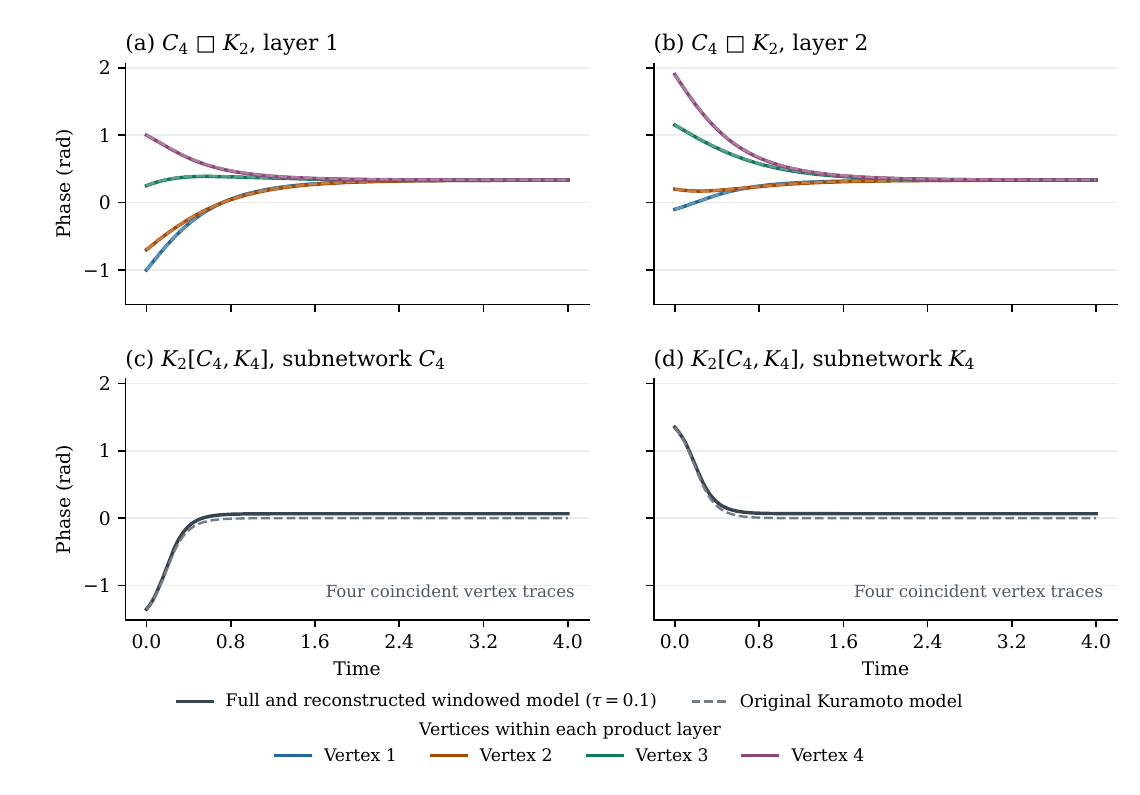}
    \caption{Phase trajectories on the Cartesian product (top) and
    the join (bottom). Solid curves show the windowed complex-valued
    Kuramoto model, and dashed curves show the original Kuramoto model.}
    \label{fig:windowed-phases}
\end{figure}

We compare the original Kuramoto model with the windowed
complex-valued Kuramoto model on the Cartesian product
\(C_4\square K_2\) and the join \(K_2[C_4,K_4]\). We use a window
length of \(\tau=0.1\) and simulate both models on \(0\leq t\leq 4\).
For the Cartesian product, the initial phases in the first layer
are \((-1,-0.7,0.25,1)\), and we add \(0.9\) to each phase in the
second layer. For the join, the initial phases are \(-1.35\) on
\(C_4\) and \(1.35\) on \(K_4\). The reduced matrix for this join is
\[
    \bar A=\begin{pmatrix}2&4\\4&3\end{pmatrix}.
\]
Figure~\ref{fig:windowed-phases} shows the phase trajectories of all
oscillators. The full and reconstructed windowed trajectories agree
to numerical precision and are shown by a single solid curve for each
oscillator. In the join, the four oscillators within each subnetwork
have identical phases throughout the simulation. For the join, the oscillators are nearly in phase in both models
by the end of the simulation. 

\begin{figure}[htbp]
    \centering
    \includegraphics[width=\linewidth]{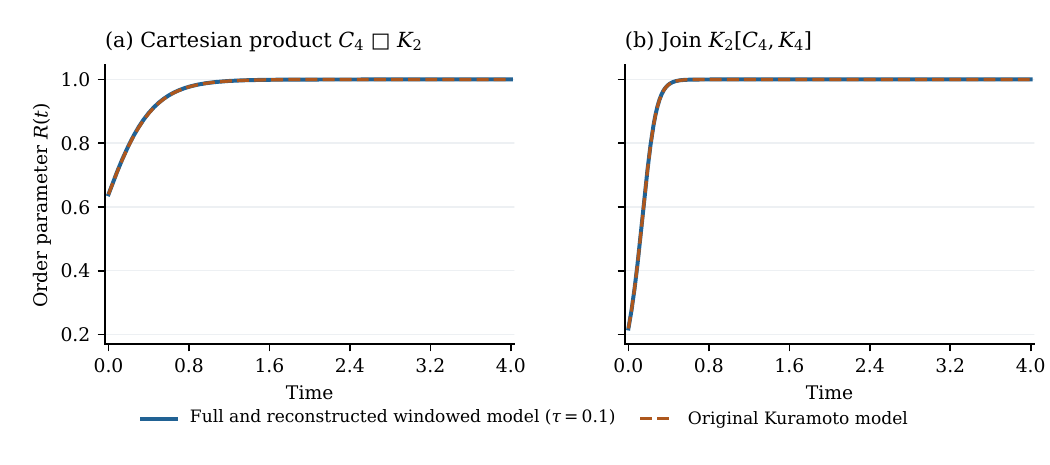}
    \caption{Kuramoto order parameter for the Cartesian product
    (left) and the join (right). The initial conditions are the
    same as in Figure~\ref{fig:windowed-phases}.}
    \label{fig:windowed-order}
\end{figure}

We also compare the Kuramoto order parameter
\[
    R(t)=\left|\frac{1}{N}\sum_{j=1}^{N}
    e^{\i\vartheta_j(t)}\right|,
\]
where \(\vartheta_j(t)\) is the phase in the model under consideration.
As shown in Figure~\ref{fig:windowed-order}, both models give nearly
the same order parameter in these examples. 

\newpage
\section*{Acknowledgments}

The results in this note were obtained a few years ago, but we did not
find time to write them up. Recent work \cite{delabays2026error} revived
our interest in the project. This work was made possible by the Visiting
Faculty Program at Argonne National Laboratory. We are grateful to Argonne
and Dr.\ Longfei Gao for providing a wonderful and supportive working
environment.

The author used ChatGPT to help check the mathematical arguments,
revise the exposition, and generate code for the figures in this
manuscript.
%\bibliographystyle{plain}
%\bibliography{references}

\end{document}